\documentclass[11pt,letterpaper]{article}
\usepackage[width=6.35in,height=9.08in,top=1in,footskip=30pt]{geometry}
\usepackage{amsmath,amssymb,amsthm,booktabs,microtype,tikz,needspace}
\usepackage{caption,titlesec,fancyhdr}
\usepackage[hidelinks,hyperfootnotes=false]{hyperref}
\hypersetup{pdftitle={Shuffles and alternatingly bi-gamma-positivity for a family of Jacobi polynomials},
  pdfauthor={Zhi-Hong Zhang and Shi-Mei Ma}}
\titleformat{\section}{\large\bfseries}{\thesection.}{.48em}{}
\titleformat{\subsection}{\normalfont\itshape}{\thesubsection.}{.48em}{}
\titlespacing*{\section}{0pt}{3ex plus .5ex}{1.5ex}
\titlespacing*{\subsection}{0pt}{2.5ex plus .4ex}{1.1ex}
\newtheorem{theorem}{Theorem}
\newtheorem{proposition}{Proposition}
\newtheorem{lemma}{Lemma}
\newtheorem{corollary}{Corollary}
\newtheorem{remark}{Remark}
\theoremstyle{definition}
\newtheorem{example}{Example}

\AtBeginDocument{%
  \setlength{\abovedisplayskip}{9pt plus 2pt minus 2pt}%
  \setlength{\belowdisplayskip}{9pt plus 2pt minus 2pt}}
\begin{document}
\thispagestyle{plain}
\noindent{\LARGE\bfseries Alternating \(\gamma\)-Positivity and Unit-Circle Interlacing for Cayley Transforms of Jacobi Polynomials\par}
\vspace{14pt}
\noindent{\large Zhi-Hong Zhang, Xin-Ying Huang and Shi-Mei Ma\par}
\smallskip
\noindent{\small\itshape School of Mathematics and Statistics, Shandong University of Technology,\\
Zibo, Shandong 255000, P.R. China\par}
\begingroup
\renewcommand{\thefootnote}{}
\footnotetext{\fontsize{9}{11}\selectfont\textit{E-mail addresses.}\enspace
\href{mailto:zhangzhihongpapers@163.com}{\texttt{zhangzhihongpapers@163.com}} (Z.-H. Zhang),
\href{mailto:shimeimapapers@163.com}{\texttt{shimeimapapers@163.com}} (S.-M.~Ma).}
\endgroup
\vspace{13pt}
\hrule height .45pt
\vspace{9pt}
\noindent
\begin{minipage}[t]{.24\linewidth}
\small\raggedright
{\scshape Keywords}\par\smallskip
Jacobi polynomials\\
Shuffles\\
Unit-circle interlacing\\
Boros--Moll polynomials
\end{minipage}\hfill
\begin{minipage}[t]{.725\linewidth}
\small
\noindent{\scshape Abstract}\enspace
Let $P_n^{(\alpha,\beta)}(z)$ denote the Jacobi polynomial
of degree $n\ge 1$. For $r>-\frac12$ and $\lambda>-2$,
put
$$J_n(z)=P_n^{(n+r+\lambda+1/2,\,-n-r-1/2)}(z).$$
We consider the symmetric decomposition
$$F_n(x)=(1+x)^nJ_n\left(\frac{x-1}{x+1}\right)
=S_n(x)+xT_n(x).$$
We prove that both $S_n(x)$ and $T_n(x)$ are strictly
alternatingly $\gamma$-positive and give explicit formulas
for their $\gamma$-coefficients. We also give a combinatorial
interpretation of the associated polynomials $M_n(x)$ and $N_n(x)$ in
terms of binary words encoding shuffles of two increasing
lists. For $n\ge 4$,
we prove that the zeros of $S_n(x)$ and $T_n(x)$ on the
open upper unit semicircle are simple and strictly
interlace when $\lambda=0$ and $-\frac12<r\le\frac12$. The Boros--Moll polynomials arise as the special case
$r=\lambda=0$.
\end{minipage}\par
\vspace{10pt}
\hrule height .45pt

\section{Introduction}

Let $P_n^{(\alpha,\beta)}(z)$ denote the Jacobi polynomial of degree $n$.
We use the standard expansion
\[
P_n^{(\alpha,\beta)}(z)
=\frac{1}{2^n}\sum_{k=0}^n
\binom{n+\alpha}{k}\binom{n+\beta}{n-k}
(z-1)^{n-k}(z+1)^k.
\]
Throughout the paper, let $n\ge1$, $r>-\frac12$, and $\lambda>-2$, and put
\[
\alpha=n+r+\lambda+\frac12,\qquad
\beta=-n-r-\frac12.
\]
We define $J_n(z)=P_n^{(n+r+\lambda+1/2,\,-n-r-1/2)}(z)$.
Thus
\[
\begin{aligned}
J_n(z)=\frac{1}{2^n}\sum_{k=0}^n
&\binom{2n+r+\lambda+\frac12}{k}
\binom{-r-\frac12}{n-k}(z-1)^{n-k}(z+1)^k.
\end{aligned}
\]
We use this finite-sum formula for the present real
parameters; no orthogonality assumption is imposed.
Expanding at $z=-1$, we obtain
\[
J_n(z)=\sum_{k=0}^n p_k(1+z)^k,
\qquad
p_k=\frac{J_n^{(k)}(-1)}{k!}.
\]
By the derivative formula for Jacobi polynomials and their
value at $z=-1$,
\begin{equation}\label{jac}
p_k
=\frac{(n+\lambda+1)_k}{2^k k!}
(-1)^{n-k}\binom{-r-\frac12}{n-k}=\frac{1}{2^k}\binom{n+\lambda+k}{k}
\frac{(r+\frac12)_{n-k}}{(n-k)!}.
\end{equation}
Here $(a)_m=a(a+1)\cdots(a+m-1)$ and $(a)_0=1$.
Thus $p_k>0$, since $r>-\frac12$ and $n+\lambda+1>0$. Thus we have $J_n(-t)>0$ for $0<t<1$.

When $r=\lambda=0$, $J_n(z)$ reduces to the following Boros--Moll polynomial (see \cite{BorosMoll2001,CPQ1}):
\begin{equation}\label{BM}
\mathcal {BM}_n(z)=\frac{1}{4^n}\sum_{k=0}^n
2^k\binom{n+k}{k}\binom{2n-2k}{n-k}(1+z)^k.
\end{equation}
Boros and Moll introduced these polynomials in their evaluation
of a quartic integral \cite{BorosMollIntegral1999}, and later gave
the Jacobi polynomial representation used here
\cite{BorosMoll2001}. Their unimodality properties were studied
in \cite{BorosMoll1999}.
Chen, Pang and Qu \cite{CPQ1} gave a combinatorial
derivation using reluctant functions and two-colored
permutations. They subsequently interpreted the coefficients
using partially two-colored permutations \cite{CPQ2}.
Ma, Qi, Yeh and Yeh \cite{MQYY} formulated a conjecture
for the reciprocal Boros--Moll polynomials, which was
proved by Dou and Sun \cite{DouSun2025}.
Chen, Yang and Zhang \cite{ChenYangZhang2018}
proved the real-rootedness of
generalized Narayana polynomials arising from the
infinite log-concavity of the Boros--Moll polynomials.
Here we study the zeros of the associated polynomials
arising from the symmetric decomposition of the
Cayley transform of the Jacobi family.

Define
\begin{equation}\label{transform}
F_n(x)=(1+x)^nJ_n\!\left(\frac{x-1}{x+1}\right)
=\sum_{k=0}^n2^kp_kx^k(1+x)^{n-k}.
\end{equation}
Its symmetric decomposition is given as follows:
\[
F_n(x)=S_n(x)+xT_n(x),\qquad
S_n(x)=x^nS_n(1/x),\quad
T_n(x)=x^{n-1}T_n(1/x).
\]
The two summands have unique expansions
\begin{equation}\label{gamma}
\begin{aligned}
S_n(x)&=\sum_{j=0}^{\lfloor n/2\rfloor}
\gamma^+_{n,j}x^j(1+x)^{n-2j},\\
T_n(x)&=\sum_{j=0}^{\lfloor(n-1)/2\rfloor}
\gamma^-_{n,j}x^j(1+x)^{n-1-2j}.
\end{aligned}
\end{equation}
A symmetric polynomial is called alternatingly $\gamma$-positive
if its $\gamma$-coefficients have alternating signs. Following~\cite{MQYY},
we call $F_n(x)$ alternatingly bi-$\gamma$-positive when both summands
in its symmetric decomposition have this property.

\begin{example}\label{cubic}
When $r=\lambda=0$ and $n=3$, we have
\[
16S_3(x)=5(1+x)^3-400x(1+x),\qquad
16T_3(x)=424(1+x)^2-320x.
\]
\end{example}

\begin{proposition}\label{T-positive}
Let $r>-\frac12$ and $\lambda>-2$. For $n\ge1$, the polynomial $T_n(x)$ is a symmetric polynomial of degree $n-1$
with strictly positive coefficients.
\end{proposition}

\begin{proof}
Put $a=r+\frac12$ and
\[
c_n=\frac{\Gamma(2n+a+\lambda+1)}
{n!\Gamma(n+\lambda+1)\Gamma(a)}>0.
\]
The Jacobi--hypergeometric identity and Euler's
integral representation for the Gauss hypergeometric
function \cite[(18.5.7) and (15.6.1)]{DLMF} give
\[
F_n(x)=c_n\int_0^1
t^{a-1}(1-t)^{n+\lambda}(x+t)^n\,dt.
\]
Since
\[
T_n(x)=\frac{F_n(x)-x^nF_n(1/x)}{x-1},
\]
we obtain
\[
\begin{aligned}
T_n(x)
={}&c_n\int_0^1t^{a-1}(1-t)^{n+\lambda}
\frac{(x+t)^n-(1+xt)^n}{x-1}\,dt.
\end{aligned}
\]
Using
\[
(x+t)^n-(1+xt)^n
=(x-1)(1-t)
\sum_{j=0}^{n-1}
(x+t)^{n-1-j}(1+xt)^j,
\]
we get
\[
\begin{aligned}
T_n(x)
={}&c_n\int_0^1t^{a-1}(1-t)^{n+\lambda+1}
\sum_{j=0}^{n-1}
(x+t)^{n-1-j}(1+xt)^j\,dt.
\end{aligned}
\]

For $0<t<1$, both $(x+t)^{n-1-j}$ and
$(1+xt)^j$ have strictly positive coefficients.
Their product has strictly positive
coefficients in every degree from $0$ to $n-1$.
The weight
$c_nt^{a-1}(1-t)^{n+\lambda+1}$
is also strictly positive on $(0,1)$ and integrable.
So every coefficient of $T_n(x)$
is strictly positive.

Finally, reversal in degree $n-1$ sends
\[
(x+t)^{n-1-j}(1+xt)^j
\quad\text{to}\quad
(x+t)^j(1+xt)^{n-1-j}.
\]
The sum is therefore symmetric. Integration preserves
this symmetry, proving the assertion.
\end{proof}

We can now present the first main result of this paper.
\begin{theorem}\label{thm:three}
For $n\ge1$, we have $\gamma^+_{n,0}=p_0=\frac{(r+\frac12)_n}{n!}$ and
\begin{align*}
(-1)^j\gamma^+_{n,j}
&=\sum_{k=2j}^n\binom{k-j-1}{j-1}2^kp_k,
&&1\le j\le\left\lfloor\frac n2\right\rfloor,\\
(-1)^j\gamma^-_{n,j}
&=\sum_{k=2j+1}^n\binom{k-j-1}{j}2^kp_k,
&&0\le j\le\left\lfloor\frac{n-1}{2}\right\rfloor.
\end{align*}
In particular, both $S_n(x)$ and $T_n(x)$ are strictly alternatingly
$\gamma$-positive.
\end{theorem}

By \eqref{gamma} and Theorem~\ref{thm:three},
\[
\begin{aligned}
S_n(-t)
&=\sum_{j=0}^{\lfloor n/2\rfloor}
(-1)^j\gamma^+_{n,j}
t^j(1-t)^{n-2j},~~
T_n(-t)
=\sum_{j=0}^{\lfloor(n-1)/2\rfloor}
(-1)^j\gamma^-_{n,j}
t^j(1-t)^{n-1-2j}.
\end{aligned}
\]
\begin{corollary}\label{negative-interval}
For $0<t<1$, we have $S_n(-t)>0$ and $T_n(-t)>0$.
\end{corollary}

The proof of Theorem~\ref{thm:three} is given in Section~2.
Section~3 relates binary words to shuffles of two increasing
lists and identifies occurrences of $10$ with left peaks.
Section~4 proves that the zeros of $S_n(x)$ and $T_n(x)$
on the open upper unit semicircle are simple and strictly
interlace.

\section{Proof of Theorem~\ref{thm:three}}
The proof of Theorem~\ref{thm:three} uses only the
symmetric decomposition and 
the elementary identity
\begin{equation}\label{finite-geometric-gamma}
1+x+\cdots+x^m
=\sum_{j=0}^{\lfloor m/2\rfloor}
(-1)^j\binom{m-j}{j}x^j(1+x)^{m-2j}.
\end{equation}
To verify it, let the right-hand side be $R_m(x)$. The coefficient
of $x^j(1+x)^{m-2j}$ in $(1+x)R_{m-1}-xR_{m-2}$ is
\[
(-1)^j\left\{\binom{m-j-1}{j}
+\binom{m-j-1}{j-1}\right\}
=(-1)^j\binom{m-j}{j},
\]
where a binomial coefficient outside its usual range is zero.
Thus $R_m=(1+x)R_{m-1}-xR_{m-2}$. 
The recurrence holds for $m\ge2$, with
$R_0(x)=1$ and $R_1(x)=1+x$.
The left-hand side of \eqref{finite-geometric-gamma}
has the same initial values and satisfies the same
recurrence. This proves the identity.

\begin{proof}[Proof of Theorem~\ref{thm:three}]
Since $F_n(x)=S_n(x)+xT_n(x)$, where $S_n(x)$ and
$T_n(x)$ are symmetric of degrees $n$ and $n-1$,
respectively, we have
\[
T_n(x)=\frac{F_n(x)-x^nF_n(1/x)}{x-1},
\qquad
S_n(x)=F_n(x)-xT_n(x).
\]
For $0\le k\le n$, write
$G_k(x)=x^k(1+x)^{n-k}$.
Its reverse with respect to degree $n$ is
\[
x^nG_k(1/x)=(1+x)^{n-k}.
\]
Thus the contribution of $2^kp_kG_k(x)$ to $T_n(x)$ is
\[
2^kp_k(1+x)^{n-k}(1+x+\cdots+x^{k-1})
\]
for $k\ge1$. Its contribution to $S_n(x)$ is
\[
-2^kp_kx(1+x)^{n-k}(1+x+\cdots+x^{k-2})
\]
for $k\ge2$.
For $k=0$, the contribution to $S_n(x)$ is
$p_0(1+x)^n$ and the contribution to $T_n(x)$ is zero.
For $k=1$, the contribution to $S_n(x)$ is zero.

Applying \eqref{finite-geometric-gamma} with $m=k-1$ gives
\[
(1+x)^{n-k}(1+x+\cdots+x^{k-1})
=
\sum_{j=0}^{\lfloor(k-1)/2\rfloor}
(-1)^j\binom{k-j-1}{j}x^j(1+x)^{n-1-2j}.
\]
For $k\ge2$, applying it with $m=k-2$ gives
\[
-x(1+x)^{n-k}(1+x+\cdots+x^{k-2})
=
\sum_{j=1}^{\lfloor k/2\rfloor}
(-1)^j\binom{k-j-1}{j-1}x^j(1+x)^{n-2j}.
\]
Since $F_n(x)=\sum_{k=0}^n2^kp_kG_k(x)$, summing these
identities with weights $2^kp_k$ gives the symmetric
decomposition of $F_n(x)$. The term $k=0$ contributes
$p_0(1+x)^n$ to $S_n(x)$ and nothing to $T_n(x)$.
Comparing coefficients in \eqref{gamma} gives the
claimed formulas.
Every summand in the two formulas is positive. For each
allowed $j$, the first sum contains the positive term
with $k=2j$, and the second contains the positive term
with $k=2j+1$. Consequently, we get
\[
\operatorname{sgn}(\gamma^+_{n,j})=(-1)^j,~~\operatorname{sgn}(\gamma^-_{n,j})=(-1)^j
\]
throughout their respective index ranges.
\end{proof}

We next record the specialization to the Boros--Moll polynomials.

\begin{corollary}\label{BM-gamma}
When $r=\lambda=0$, we have
\[
p_k=\frac{2^k}{4^n}
\binom{n+k}{k}\binom{2n-2k}{n-k},
\qquad
\gamma^+_{n,0}=\frac1{4^n}\binom{2n}{n},
\]
and the remaining entries of the two $\gamma$-vectors are given by
\[
\begin{aligned}
(-1)^j\gamma^+_{n,j}
&=\frac1{4^n}\sum_{k=2j}^n
4^k\binom{k-j-1}{j-1}
\binom{n+k}{k}\binom{2n-2k}{n-k},~~1\le j\le\left\lfloor\frac n2\right\rfloor,\\[2mm]
(-1)^j\gamma^-_{n,j}
&=\frac1{4^n}\sum_{k=2j+1}^n
4^k\binom{k-j-1}{j}
\binom{n+k}{k}\binom{2n-2k}{n-k},~~0\le j\le\left\lfloor\frac{n-1}{2}\right\rfloor.
\end{aligned}
\]
\end{corollary}

\begin{proof}
When $r=\lambda=0$, we have
\[
p_k=\frac1{2^k}\binom{n+k}{k}
\frac{(\frac12)_{n-k}}{(n-k)!}.
\]
For every nonnegative integer $m$,
\[
\left(\frac12\right)_m
=\frac{1\cdot3\cdots(2m-1)}{2^m}
=\frac{(2m)!}{4^m m!}.
\]
Consequently,
\[
\frac{(\frac12)_m}{m!}
=\frac{(2m)!}{4^m(m!)^2}
=\frac1{4^m}\binom{2m}{m}.
\]
Taking $m=n-k$ gives
\[
\begin{aligned}
p_k
&=\frac1{2^k}\binom{n+k}{k}
  \frac1{4^{n-k}}\binom{2n-2k}{n-k}\\
&=\frac{2^k}{4^n}
  \binom{n+k}{k}\binom{2n-2k}{n-k}.
\end{aligned}
\]
In particular,
\[
2^kp_k=\frac{4^k}{4^n}
\binom{n+k}{k}\binom{2n-2k}{n-k}.
\]
Substituting this expression into the two formulas of
Theorem~\ref{thm:three} yields the asserted identities.
\end{proof}

The first and last coefficients of the two $\gamma$-polynomials
have particularly simple forms.

\begin{corollary}\label{gamma-endpoints}
The constant coefficients of the two $\gamma$-polynomials,
and their highest-degree coefficients in the single-term
cases, are
\[
\begin{array}{c|c|c}
&\text{Constant coefficient}&\text{Highest-degree coefficient (single-term case)}\\
\hline
\gamma^+&
\dfrac{(r+\frac12)_n}{n!}&
(-1)^{n/2}\binom{2n+\lambda}{n}
\quad(n\text{ even})\\[3mm]
\gamma^-&
\binom{2n+r+\lambda+\frac12}{n}
-\dfrac{(r+\frac12)_n}{n!}&
(-1)^{(n-1)/2}\binom{2n+\lambda}{n}
\quad(n\text{ odd}).
\end{array}
\]
\end{corollary}

\begin{proof}
The constant terms follow by taking $j=0$ in
Theorem~\ref{thm:three} and using
\[
\sum_{k=0}^n2^kp_k=J_n(1)
=\binom{2n+r+\lambda+\frac12}{n}.
\]
When $n$ is even and $j=n/2$ in the first sum, or
$n$ is odd and $j=(n-1)/2$ in the second sum, the
sole contributing term is $k=n$. Since
\[
2^np_n=\binom{2n+\lambda}{n},
\]
the stated highest-degree coefficients follow.
\end{proof}

\section{Binary words and shuffles}

Define $M_n(x)$ and $N_n(x)$ by
\[
\begin{aligned}
S_n(x)&=(1+x)^n
M_n\left(\frac{-4x}{(1+x)^2}\right),~~
T_n(x)=2(1+x)^{n-1}
N_n\left(\frac{-4x}{(1+x)^2}\right).
\end{aligned}
\]
Recall that
\[
F_n(x)=(1+x)^nJ_n\left(\frac{x-1}{x+1}\right)
=S_n(x)+xT_n(x).
\]
We obtain
\begin{equation}\label{bridge}
J_n(z)=M_n(z^2-1)+(1+z)N_n(z^2-1).
\end{equation}

A left peak of a permutation $\pi_1\cdots\pi_m$ is an
index $i$, $1\le i<m$, such that
$\pi_{i-1}<\pi_i>\pi_{i+1}$, where $\pi_0=0$, see \cite{MFMY} for instance.
A shuffle of two words preserves the order of the letters
within each word.
We now explain the relation between shuffles and binary words.

Let $A=(a_1<\cdots<a_h)$ and $B=(b_1<\cdots<b_\ell)$
be two disjoint increasing lists of positive integers such that $a_i<b_j$
for all $i,j$. A shuffle of $A$ and $B$
is an interleaving of their letters that preserves the order
within each list. After standardization, their shuffle is a
permutation of $[h+\ell]$.

Given a shuffle, write $0$ for each letter from $A$ and
$1$ for each letter from $B$.
Conversely, a binary word with $h$ zeros and $\ell$ ones
determines a unique shuffle: the zeros are replaced by
$a_1,\ldots,a_h$, respectively, and the ones by
$b_1,\ldots,b_\ell$, respectively.
For example, the word $1010$ corresponds to the shuffle
$b_1a_1b_2a_2=3142$ when $A=(1,2)$ and $B=(3,4)$.
An occurrence of $10$ in a binary word corresponds to
a {\it descent} in the shuffle, since every letter of $B$
exceeds every letter of $A$. Moreover, the letter from
$B$ is larger than every preceding letter of the shuffle.
Thus each such descent is a {\it left peak}. Conversely, every
descent in the shuffle must be of type $10$. Let $\operatorname{occ}_{10}(w)$ denote the number of
occurrences of the consecutive subword $10$ in $w$. Then
\[
\operatorname{lpk}(\pi)=\operatorname{occ}_{10}(w).
\]
For example, the word $1010$ gives the shuffle $3142$.
Its two occurrences of $10$ correspond to the left peaks
at positions $1$ and $3$.

The six shuffles of $(1,2)$ and $(3,4)$ are listed below.
\[
\begin{array}{ccl@{\qquad\qquad}ccl}
\multicolumn{3}{c}{\text{Ending in }0}&
\multicolumn{3}{c}{\text{Ending in }1}\\
\cmidrule(lr){1-3}\cmidrule(lr){4-6}
\text{Word}&\text{Shuffle}&\text{Left-peak positions}&
\text{Word}&\text{Shuffle}&\text{Left-peak positions}\\
\midrule
0110&1342&3   &0011&1234&\text{none}\\
1010&3142&1,3 &0101&1324&2\\
1100&3412&2   &1001&3124&1\\
\midrule
\multicolumn{3}{c}{2x+x^2}&\multicolumn{3}{c}{1+2x}\\
\bottomrule
\end{array}
\]

For $1\le k\le n$, assign weight $p_kx^{\operatorname{occ}_{10}(w)}$
to each binary word $w$ of length $k-1$. Define
\[
\begin{aligned}
U_n(x)
&=p_1+\sum_{k=2}^n p_k
  \sum_{\substack{w\in\{0,1\}^{k-1}\\w\text{ ends in }0}}
  x^{\operatorname{occ}_{10}(w)},\\
V_n(x)
&=\sum_{k=2}^n p_k
  \sum_{\substack{w\in\{0,1\}^{k-1}\\w\text{ ends in }1}}
  x^{\operatorname{occ}_{10}(w)}.
\end{aligned}
\]
Here the term $p_1$ in $U_n(x)$ accounts for the empty word.
Recall that
$J_n(z)=\sum_{k=0}^np_k(1+z)^k$.
We can now present the following result.

\begin{theorem}\label{wordsThm}
For $n\ge1$, we have
\begin{equation}\label{shift}
\begin{aligned}
M_n(x-1)&=p_0+(x-1)V_n(x),~~
N_n(x-1)=U_n(x)+V_n(x).
\end{aligned}
\end{equation}
\end{theorem}
\begin{proof}
Note that
\[
\frac{J_n(z)-p_0}{1+z}
=\sum_{k=1}^n p_k(1+z)^{k-1}.
\]
We first show that
\begin{equation}\label{wordGF1}
\sum_{k=1}^n p_k(1+z)^{k-1}
=U_n(z^2)+zV_n(z^2).
\end{equation}
Fix $k\ge2$. For each choice of $1$ or $z$ in the expansion of
$(1+z)^{k-1}$, construct a binary word as follows.
Start with $w_0=0$. If the next choice is $1$, set
$w_i=w_{i-1}$; if it is $z$, set
$w_i=1-w_{i-1}$, for $1\le i\le k-1$.
Delete $w_0$. The remaining word
$w_1\cdots w_{k-1}$ is a binary word of length $k-1$.
This correspondence is bijective, since the choices are
uniquely recovered by comparing consecutive letters after
restoring the initial $0$. The exponent of $z$ in the expansion of $(1+z)^{k-1}$
is the number of changes in the resulting sequence.
The first change is $01$, since the initial letter is
$0$. After a change $01$, the current letter is $1$,
so the next change, if any, must be $10$. After a
change $10$, the next change must be $01$.
Thus the changes alternate between $01$ and $10$,
beginning with $01$. The number of occurrences of $10$ is unchanged
when the initial $0$ is deleted. Hence, if $w$ contains
$j$ occurrences of $10$, the number of changes is
$2j$ when $w$ ends in $0$ and $2j+1$ when $w$ ends in $1$.
Thus
\[
(1+z)^{k-1}
=
\sum_{\substack{w\in\{0,1\}^{k-1}\\w\text{ ends in }0}}
z^{2\operatorname{occ}_{10}(w)}
+
\sum_{\substack{w\in\{0,1\}^{k-1}\\w\text{ ends in }1}}
z^{2\operatorname{occ}_{10}(w)+1}.
\]
For $k=1$, the only word is the empty word, which
contributes $p_1$ to $U_n(x)$. Multiplying by $p_k$ and
summing over $1\le k\le n$ proves \eqref{wordGF1}.

It follows that
\[
\begin{aligned}
J_n(z)
&=p_0+(1+z)\bigl(U_n(z^2)+zV_n(z^2)\bigr)\\
&=p_0+(z^2-1)V_n(z^2) +(1+z)\bigl(U_n(z^2)+V_n(z^2)\bigr).
\end{aligned}
\]
On the other hand, from~\eqref{bridge}, we see that
$J_n(z)=M_n(z^2-1)+(1+z)N_n(z^2-1)$.
Comparing odd parts gives
\[
N_n(z^2-1)=U_n(z^2)+V_n(z^2).
\]
Comparing even parts then gives
\[
\begin{aligned}
M_n(z^2-1)+N_n(z^2-1)
={}&p_0+(z^2-1)V_n(z^2)+U_n(z^2)+V_n(z^2).
\end{aligned}
\]
Substituting the identity for $N_n$ yields
$M_n(z^2-1)=p_0+(z^2-1)V_n(z^2)$.
Replacing $z^2$ by $x$ in the last two identities proves
\eqref{shift}.
\end{proof}

The identities in~\eqref{shift} also give a direct interpretation of the
coefficients of $M_n$ and $N_n$. Replacing $x$ by $1+x$
in \eqref{shift}, we have
\[
\begin{aligned}
M_n(x)&=p_0+xV_n(1+x),\\
N_n(x)&=U_n(1+x)+V_n(1+x).
\end{aligned}
\]
Each occurrence of $10$ may therefore be marked or left
unmarked. For $[x^j]N_n(x)$ we mark $j$ occurrences of
$10$. For $[x^j]M_n(x)$, with $j\ge1$, we mark $j-1$
occurrences of $10$ and also the final letter $1$.
This gives the corresponding weighted counting
interpretations.

\begin{proposition}\label{UV-explicit}
The polynomials $U_n(x)$ and $V_n(x)$ are given by
\[
\begin{aligned}
U_n(x)
&=p_1+\sum_{k=2}^n p_k
\sum_{j=0}^{\lfloor(k-1)/2\rfloor}
\binom{k-1}{2j}x^j,\\[2mm]
V_n(x)
&=\sum_{k=2}^n p_k
\sum_{j=0}^{\lfloor(k-2)/2\rfloor}
\binom{k-1}{2j+1}x^j.
\end{aligned}
\]
\end{proposition}
\begin{proof}
Fix $k\ge2$. Start with an initial letter $w_0=0$.
Each of the next $k-1$ letters is either equal to the
preceding letter or different from it. Thus a binary word
$w_1\cdots w_{k-1}$ is uniquely determined by the set
\[
D=\{i\in\{1,\ldots,k-1\}:w_i\ne w_{i-1}\}.
\]
Conversely, every subset of $\{1,\ldots,k-1\}$
determines a unique binary word.
Since the initial letter is $0$, the changes, when they
occur, alternate between $01$ and $10$, beginning with
$01$. If the resulting word ends in $0$, the number of
changes is even, say $2j$. The word then contains exactly
$j$ occurrences of $10$. Hence the number of such words is
\[
\binom{k-1}{2j}.
\]
If the word ends in $1$, the number of changes is odd,
say $2j+1$. The word then contains exactly $j$ occurrences
of $10$, and the number of such words is
\[
\binom{k-1}{2j+1}.
\]
It follows that the generating polynomials for words of
length $k-1$ ending in $0$ and $1$ are, respectively,
\[
\sum_{j=0}^{\lfloor(k-1)/2\rfloor}
\binom{k-1}{2j}x^j
\quad\text{and}\quad
\sum_{j=0}^{\lfloor(k-2)/2\rfloor}
\binom{k-1}{2j+1}x^j.
\]
Multiplying by $p_k$ and summing over $2\le k\le n$
gives the asserted formulas. The empty word contributes
$p_1$ to $U_n(x)$. This completes the proof.
\end{proof}

The Jacobi recurrence induces a differential
system for $M_n(x)$ and $N_n(x)$.
\begin{proposition}\label{MN-rec}
Let $\lambda=0$ and $a=r+\frac12>0$.
The polynomials $M_n(x)$ and $N_n(x)$
satisfy
\[
\begin{aligned}
(n+1)M_{n+1}(x)
={}&(n+a)M_n(x)+(n+2)xN_n(x)+2x(x+1)N_n'(x),\\[2mm]
(n+1)N_{n+1}(x)
={}&(n+1)M_n(x)+2(x+1)M_n'(x)+(a+3n+3)N_n(x)+4(x+1)N_n'(x).
\end{aligned}
\]
The initial values are $M_1(x)=a$ and $N_1(x)=1$.
\end{proposition}

\begin{proof}
By the Jacobi recurrence,
\[
\begin{aligned}
(n+1)J_{n+1}(z)
={}&(2n+1+a+(n+1)z)J_n(z)+z(1+z)J_n'(z).
\end{aligned}
\]
Put $x=z^2-1$. By \eqref{bridge} and the chain rule,
\[
\begin{aligned}
J_n(z)&=M_n(x)+(1+z)N_n(x),\\
J_n'(z)&=2zM_n'(x)+N_n(x)
          +2z(1+z)N_n'(x).
\end{aligned}
\]
Substituting these expressions into the Jacobi recurrence
and using
\[
z=(1+z)-1,\qquad
(1+z)^2=x+2(1+z),
\]
we obtain
\[
\begin{aligned}
(n+1)J_{n+1}(z)
={}&(n+a)M_n(x)+(n+2)xN_n(x)+2x(x+1)N_n'(x)\\
&+(1+z)\bigl((n+1)M_n(x)
+2(x+1)M_n'(x)\\
&\qquad +(a+3n+3)N_n(x)
+4(x+1)N_n'(x)\bigr).
\end{aligned}
\]
On the other hand, \eqref{bridge} gives
\[
(n+1)J_{n+1}(z)
=(n+1)M_{n+1}(x)
 +(n+1)(1+z)N_{n+1}(x).
\]
Comparing the coefficients of $1$ and $1+z$, we obtain
the two asserted recurrences.
\end{proof}

\begin{corollary}\label{MN-values}
For $\lambda=0$ and $0<a\le1$, we have
\[
\begin{aligned}
M_n(0)&=\frac{(a)_n}{n!},~~
N_n(0)=\frac12\left(
\binom{2n+a}{n}-\frac{(a)_n}{n!}
\right).
\end{aligned}
\]
When $a=\frac12$, we have
\[
M_n(0)=\frac1{4^n}\binom{2n}{n}.
\]
\end{corollary}

\begin{proof}
The first expression follows from \eqref{shift}.
For the second, there are $2^{k-1}$ binary words
of length $k-1$. Hence
\[
N_n(0)=\sum_{k=1}^n2^{k-1}p_k
=\frac{J_n(1)-p_0}{2}.
\]
Since
\[
J_n(1)=\binom{2n+a}{n},
\qquad
p_0=\frac{(a)_n}{n!},
\]
the result follows.
\end{proof}

\section{The zeros of $S_n(x)$ and $T_n(x)$}
When $r=\lambda=0$, the polynomials $J_n(z)$ reduce to
the Boros--Moll polynomials $\mathcal {BM}_n(z)$, and 
the first four pairs of associated symmetric polynomials are listed as follows:
\[
\begin{aligned}
S_2(x)&=\frac38(x^2-14x+1),~~
T_2(x)=\frac{15}{2}(1+x),\\[2mm]
S_3(x)&=\frac5{16}(1+x)(x^2-78x+1),~~
T_3(x)=\frac12(53x^2+66x+53),\\[2mm]
S_4(x)&=\frac5{128}
(7x^4-2356x^3-2934x^2-2356x+7),~~
T_4(x)=\frac{15}{16}(1+x)(101x^2+34x+101),\\[2mm]
S_5(x)&=\frac{63}{256}(1+x)
(x^4-1388x^3-474x^2-1388x+1),\\
T_5(x)&=\frac{21}{64}
(1049x^4+1444x^3+1558x^2+1444x+1049).
\end{aligned}
\]

We now consider the zeros of
the symmetric parts for the larger
parameter range:
\[
\lambda=0,\qquad -\frac12<r\le\frac12.
\]

\begin{theorem}\label{ST-interlacing}
Let $\lambda=0$ and $-\frac12<r\le\frac12$. For $n\ge4$,
the zeros of $S_n(x)$ and $T_n(x)$ on the open upper unit
semicircle are simple and strictly interlace. Their
zeros on the lower open unit semicircle are determined by
complex conjugation.
\end{theorem}

\begin{figure}[ht]
\centering
\begin{tikzpicture}[scale=2.2]
\draw[thick] (0,0) circle (1);
\draw[->] (-1.35,0)--(1.35,0) node[right] {$\Re x$};
\draw[->] (0,-1.3)--(0,1.3) node[above] {$\Im x$};

\foreach \a in {81,-81,147,-147}{
  \fill[blue] (\a:1) circle (1.5pt);
}

\foreach \a in {99,-99}{
  \draw[red,thick,fill=white] (\a:1) circle (2pt);
}

\draw[red,thick,fill=white] (-1,0) circle (2pt);

\node[blue] at (1.12,0.72) {$T_5$};
\node[red] at (-0.45,1.12) {$S_5$};
\node[blue] at (-0.85,0.55) {$T_5$};
\node[red] at (-1.18,-0.25) {$S_5$};

\node[below] at (1,0) {$1$};
\node[below] at (-1,0) {$-1$};
\node[below right] at (0,0) {$0$};
\end{tikzpicture}
\caption{A schematic illustration of the zeros of
$S_5(x)$ and $T_5(x)$ on the unit circle.}
\label{fig:ST-zeros}
\end{figure}
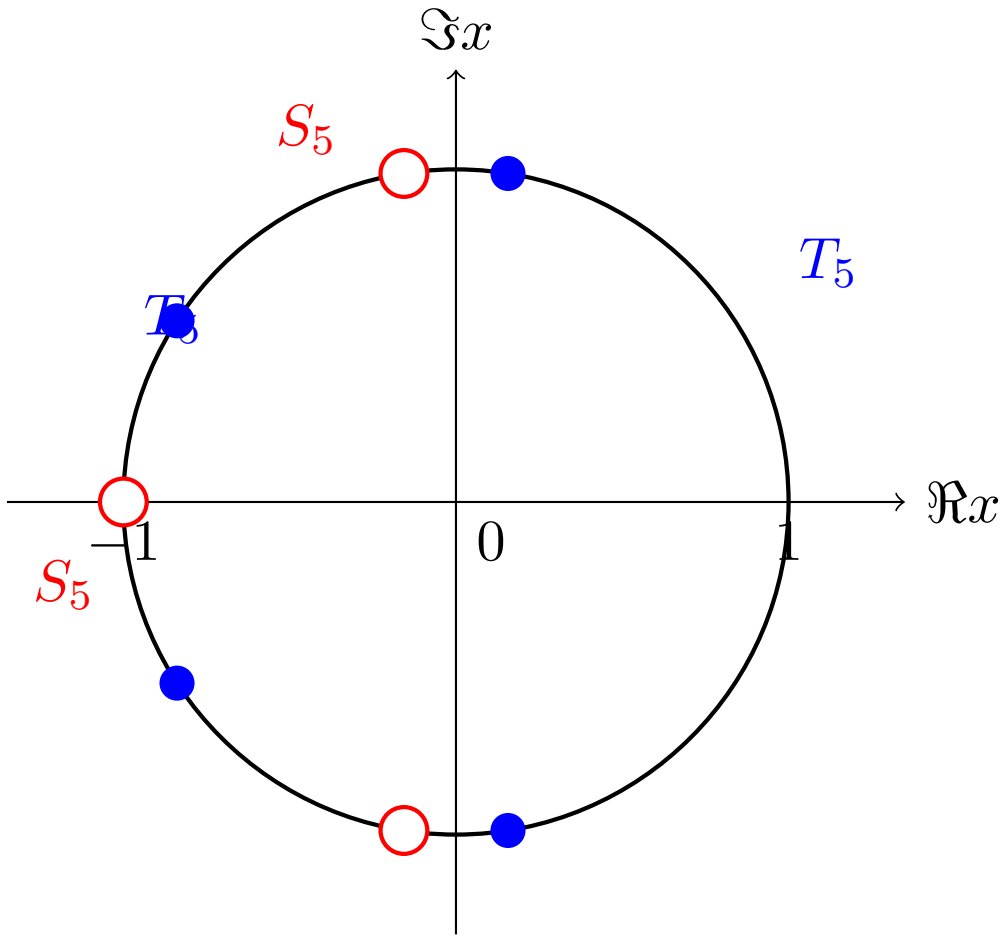

Theorem~\ref{ST-interlacing} shows that the zeros of
$S_n(x)$ and $T_n(x)$ alternate on the upper unit
semicircle. In Fig.~\ref{fig:ST-zeros}, we illustrate this
alternation when $n=5$ and $r=\lambda=0$.

Let $\mathrm{i}=\sqrt{-1}$. The following result will be used in our discussion.
\begin{lemma}\label{sign-lemma}
Let $\lambda=0$ and $-\frac12<r\le\frac12$. For $n\ge1$
and $y>0$, we have
\[
\begin{aligned}
\Im\bigl((1-\mathrm i y)^nJ_n(\mathrm i y)\bigr)&<0,\\
\Re\bigl((1-\mathrm i y)^{n+1}J_n(\mathrm i y)\bigr)&>0.
\end{aligned}
\]
\end{lemma}
\begin{proof}
Put $a=r+\frac12$, so that $0<a\le1$. When $\lambda=0$,
we have
\[
p_k=\frac1{2^k}\binom{n+k}{k}
\frac{(a)_{n-k}}{(n-k)!}.
\]
We first derive the recurrence
\begin{equation}\label{jacobi-rec}
(n+1)J_{n+1}(z)
=\bigl(2n+1+a+(n+1)z\bigr)J_n(z)
+z(1+z)J_n'(z),
\end{equation}
where $J_0(z)=1$.
For $1\le k\le n$, the coefficient of $(1+z)^k$
on the right-hand side is
\[
(n+a-k)p_k+(n+k)p_{k-1}.
\]
Using the formula for $p_k$, this becomes
\[
\begin{aligned}
&\frac{(a)_{n-k+1}}{2^k(n-k+1)!}
\left\{
(n-k+1)\binom{n+k}{k}
+2(n+k)\binom{n+k-1}{k-1}
\right\}\\
&\quad=
\frac{(a)_{n-k+1}}{2^k(n-k+1)!}
(n+k+1)\binom{n+k}{k}\\
&\quad=
\frac{n+1}{2^k}\binom{n+k+1}{k}
\frac{(a)_{n-k+1}}{(n-k+1)!}.
\end{aligned}
\]
This is $(n+1)$ times the coefficient of $(1+z)^k$
in $J_{n+1}(z)$.
For $k=0$, the coefficient on the right-hand side
of \eqref{jacobi-rec} is $(n+a)p_0$, which equals
\[
(n+1)\frac{(a)_{n+1}}{(n+1)!}.
\]
For $k=n+1$, it is $(2n+1)p_n$, which equals
\[
(n+1)\frac1{2^{n+1}}\binom{2n+2}{n+1}.
\]
Thus the two endpoint coefficients also agree, proving
\eqref{jacobi-rec}.

Set $Q_n(y)=(1-\mathrm i y)^nJ_n(\mathrm i y)$.
Differentiating with respect to $y$ gives
\[
(1-\mathrm i y)^{n+1}J_n'(\mathrm i y)
=-\mathrm i(1-\mathrm i y)Q_n'(y)+nQ_n(y).
\]
Substituting $z=\mathrm i y$ in \eqref{jacobi-rec}
and using this identity, we obtain
\begin{equation}\label{Q-rec}
\begin{aligned}
(n+1)Q_{n+1}(y)
={}&(2n+1+a+y^2-\mathrm i ay)Q_n(y)+y(1+y^2)Q_n'(y).
\end{aligned}
\end{equation}
Multiplying \eqref{Q-rec} by $1-\mathrm i y$ and
using
$(1-\mathrm i y)Q_n'
=\bigl((1-\mathrm i y)Q_n\bigr)'
+\mathrm i Q_n$, we find
\begin{equation}\label{Q-rec2}
\begin{aligned}
&(n+1)(1-\mathrm i y)Q_{n+1}(y)\\
&=\bigl(2n+1+a+\mathrm i(1-a)y\bigr)
(1-\mathrm i y)Q_n(y)+y(1+y^2)
\bigl((1-\mathrm i y)Q_n(y)\bigr)'.
\end{aligned}
\end{equation}
Here we used
\[
\begin{aligned}
&(1-\mathrm i y)(2n+1+a+y^2-\mathrm i ay)
+\mathrm i y(1+y^2)\\
&\qquad=
\bigl(2n+1+a+\mathrm i(1-a)y\bigr)(1-\mathrm i y).
\end{aligned}
\]

Taking minus the imaginary part of \eqref{Q-rec}
and the real part of \eqref{Q-rec2}, respectively,
we obtain
\[
\begin{aligned}
&(n+1)(-\Im Q_{n+1})\\
&=(2n+1+a+y^2)(-\Im Q_n)+ay\bigl(\Re((1-\mathrm i y)Q_n)-y\Im Q_n\bigr)+y(1+y^2)(-\Im Q_n)',
\end{aligned}
\]
and
\[
\begin{aligned}
&(n+1)\Re((1-\mathrm i y)Q_{n+1})\\
&=(2n+1+a)\Re((1-\mathrm i y)Q_n)+(1-a)y\bigl(-(1+y^2)\Im Q_n
+y\Re((1-\mathrm i y)Q_n)\bigr)\\
&\quad+y(1+y^2)
\bigl(\Re((1-\mathrm i y)Q_n)\bigr)'.
\end{aligned}
\]

We prove by induction that $-\Im Q_n(y)$ and
$\Re((1-\mathrm i y)Q_n(y))$ have nonnegative coefficients.
This holds for $n=0$, since $Q_0(y)=1$.
Suppose it holds for $n$. The identities
\[
\begin{aligned}
\Re Q_n
&=\Re((1-\mathrm i y)Q_n)-y\Im Q_n,\\
-\Im((1-\mathrm i y)Q_n)
&=-(1+y^2)\Im Q_n+y\Re((1-\mathrm i y)Q_n)
\end{aligned}
\]
show that both $\Re Q_n$ and
$-\Im((1-\mathrm i y)Q_n)$ have nonnegative
coefficients. Since $0<a\le1$, the two recurrences
then show that $-\Im Q_{n+1}$ and
$\Re((1-\mathrm i y)Q_{n+1})$ also have
nonnegative coefficients. Here we use that
differentiation preserves nonnegative coefficients.
Thus the induction is complete.

It remains to prove strict positivity. From
\eqref{jac} and the definition of $Q_n$, we have
\[
\Re Q_n(0)=J_n(0)=\sum_{k=0}^n p_k>0.
\]
Moreover, differentiating $Q_n$ at $y=0$ gives
\[
\left.\frac{d}{dy}(-\Im Q_n(y))\right|_{y=0}
=nJ_n(0)-J_n'(0)
=\sum_{k=0}^{n-1}(n-k)p_k>0.
\]
Thus $\Re((1-\mathrm i y)Q_n(y))$ has a positive
constant term, and $-\Im Q_n(y)$ has a positive
coefficient of $y$. Together with the nonnegativity
of their coefficients, this proves
$-\Im Q_n(y)>0$ and $\Re((1-\mathrm i y)Q_n(y))>0$.
This completes the proof.
\end{proof}

\begin{lemma}\label{angle-lemma}
Let $\lambda=0$, $-\frac12<r\le\frac12$ and $n\ge2$.
The polynomial $M_n(x)$ has exactly one zero in $(-1,0)$.
Its remaining zeros are
$-\sec^2\varphi_k$,
where
\[
\max\left\{\theta_k,\frac{k\pi}{n-1}\right\}
<\varphi_k<
\frac{(k+\frac12)\pi}{n},~~1\le k\le\left\lfloor\frac n2\right\rfloor-1.
\]
The zeros of $N_n(x)$ are
$-\sec^2\theta_k$,
where
\[
\frac{k\pi}{n}<\theta_k<
\frac{(k+\frac12)\pi}{n+1},~~
1\le k\le\left\lfloor\frac{n-1}{2}\right\rfloor.
\]
All these zeros are simple.
\end{lemma}
\begin{proof}
By \eqref{shift}, we have
$M_n(x)=p_0+xV_n(1+x)$.
Since $0<a=r+\frac12\le1$, we have
\[
p_0=\frac{(a)_n}{n!}\le1.
\]
The all-one word of length $n-1$ contributes $p_n$ to
$V_n(0)$. Moreover, for $n\ge2$,
$$p_n=\frac1{2^n}\binom{2n}{n}
=\prod_{j=1}^n\frac{n+j}{2j}>1.$$
Consequently,
$M_n(-1)=p_0-V_n(0)<0<M_n(0)$.
Thus $M_n(x)$ has a zero in $(-1,0)$.

For the zeros below $-1$, put
\[
y=\tan\theta,\qquad x=-\sec^2\theta,
\qquad 0<\theta<\frac{\pi}{2}.
\]
By \eqref{bridge},
\[
\begin{aligned}
\Im J_n(\mathrm i y)&=yN_n(x),~~
\Im\bigl((1-\mathrm i y)J_n(\mathrm i y)\bigr)
=-yM_n(x).
\end{aligned}
\]
We also have
$1-\mathrm i y=\sec\theta\,e^{-\mathrm i\theta}$.

We first locate the zeros of $N_n(x)$.
At $\theta=k\pi/n$,
$(1-\mathrm i y)^n=(-1)^k\sec^n\theta$.
Hence
\[
\begin{aligned}
&\Im\bigl((1-\mathrm i y)^nJ_n(\mathrm i y)\bigr)=(-1)^k y\sec^n\theta\,N_n(x).
\end{aligned}
\]
The first inequality in Lemma~\ref{sign-lemma} gives
$(-1)^kN_n(-\sec^2\theta)<0$.

At $\theta=(k+\frac12)\pi/(n+1)$, we have
\[
(1-\mathrm i y)^{n+1}
=(-1)^k(-\mathrm i)\sec^{n+1}\theta.
\]
Therefore,
\[
\begin{aligned}
&\Re\bigl((1-\mathrm i y)^{n+1}J_n(\mathrm i y)\bigr)=(-1)^k y\sec^{n+1}\theta\,N_n(x).
\end{aligned}
\]
The second inequality in Lemma~\ref{sign-lemma} gives
$(-1)^kN_n(-\sec^2\theta)>0$.
For $1\le k\le\lfloor(n-1)/2\rfloor$, we have
\[
\frac{k\pi}{n}
<
\frac{(k+\frac12)\pi}{n+1}.
\]
The intermediate value theorem gives a zero
$-\sec^2\theta_k$ in each stated interval.

We next locate the zeros of $M_n(x)$.
At the first endpoint $\theta=k\pi/(n-1)$, we have
\[
(1-\mathrm i y)^{n-1}
=(-1)^k\sec^{n-1}\theta.
\]
Using \eqref{bridge}, we obtain
\[
\begin{aligned}
&(1-\mathrm i y)^nJ_n(\mathrm i y)=(1-\mathrm i y)^{n-1}
\bigl((1-\mathrm i y)J_n(\mathrm i y)\bigr).
\end{aligned}
\]
Consequently,
\[
\begin{aligned}
&\Im\bigl((1-\mathrm i y)^nJ_n(\mathrm i y)\bigr)=-(-1)^k y\sec^{n-1}\theta\,M_n(x).
\end{aligned}
\]
The first inequality in Lemma~\ref{sign-lemma} gives
$(-1)^kM_n(-\sec^2\theta)>0$.

At the second endpoint $\theta=(k+\frac12)\pi/n$,
we have
$(1-\mathrm i y)^n
=(-1)^k(-\mathrm i)\sec^n\theta$.
By \eqref{bridge}, we arrive at
\[
(1-\mathrm i y)J_n(\mathrm i y)
=(1-\mathrm i y)M_n(x)+(1+y^2)N_n(x).
\]
Taking real parts after multiplication by
$(1-\mathrm i y)^n$, we obtain
\[
\begin{aligned}
&\Re\bigl((1-\mathrm i y)^{n+1}J_n(\mathrm i y)\bigr)=(-1)^{k+1}y\sec^n\theta\,M_n(x).
\end{aligned}
\]
The second inequality in Lemma~\ref{sign-lemma} therefore gives
$(-1)^kM_n(-\sec^2\theta)<0$.
Thus the two endpoints have opposite signs.
We can also use $\theta_k$ as a left endpoint. Indeed,
$N_n(-\sec^2\theta_k)=0$, so \eqref{bridge} gives
\[
J_n(\mathrm i\tan\theta_k)
=M_n(-\sec^2\theta_k).
\]
By the bounds for $\theta_k$,
\[
k\pi<n\theta_k
<\frac{n}{n+1}\left(k+\frac12\right)\pi
<\left(k+\frac12\right)\pi.
\]
Hence
$\operatorname{sgn}(\sin(n\theta_k))=(-1)^k$.
Since
$1-\mathrm i\tan\theta_k
=\sec\theta_k e^{-\mathrm i\theta_k}$,
we have
\[
\begin{aligned}
&\Im\bigl((1-\mathrm i\tan\theta_k)^n
J_n(\mathrm i\tan\theta_k)\bigr)=-\sec^n\theta_k\sin(n\theta_k)
M_n(-\sec^2\theta_k).
\end{aligned}
\]
The first inequality in Lemma~\ref{sign-lemma} shows
that this expression is negative. Therefore,
\[
(-1)^kM_n(-\sec^2\theta_k)>0.
\]
In conclusion, both $\theta_k$ and $k\pi/(n-1)$ give the required
left-endpoint sign. Since
\[
\theta_k<
\frac{(k+\frac12)\pi}{n+1}
<
\frac{(k+\frac12)\pi}{n}
\]
and
\[
\frac{k\pi}{n-1}
<
\frac{(k+\frac12)\pi}{n}
\]
for $1\le k\le\lfloor n/2\rfloor-1$,
the larger of the two left endpoints still has the
required sign. The intermediate value theorem therefore
gives a zero $-\sec^2\varphi_k$ in each stated interval.

For every $k$ for which $\varphi_k$ is defined, we have
$\theta_k<\varphi_k$.
Moreover, whenever $\theta_{k+1}$ exists,
\[
\varphi_k<\frac{(k+\frac12)\pi}{n}
<\frac{(k+1)\pi}{n}<\theta_{k+1}.
\]
By Theorem~\ref{thm:three}, the degrees of $M_n$ and
$N_n$ are $\lfloor n/2\rfloor$ and
$\lfloor(n-1)/2\rfloor$, respectively. The intervals
above give $\lfloor n/2\rfloor-1$ distinct zeros of
$M_n$ below $-1$ and one zero in $(-1,0)$, and
$\lfloor(n-1)/2\rfloor$ distinct zeros of $N_n$.
These numbers equal their respective degrees.
Thus all their zeros are simple, and the lemma follows.
\end{proof}

\begin{proof}[Proof of Theorem~\ref{ST-interlacing}]
By the definitions of $S_n(x)$ and $T_n(x)$, we have
\[
\begin{aligned}
S_n(e^{2\mathrm i\theta})
&=(1+e^{2\mathrm i\theta})^n
M_n(-\sec^2\theta),~~
T_n(e^{2\mathrm i\theta})=2(1+e^{2\mathrm i\theta})^{n-1}
N_n(-\sec^2\theta).
\end{aligned}
\]
Here we used
\[
\frac{-4e^{2\mathrm i\theta}}
{(1+e^{2\mathrm i\theta})^2}
=-\sec^2\theta.
\]
Since $1+e^{2\mathrm i\theta}\ne0$ for
$0<\theta<\pi/2$, Lemma~\ref{angle-lemma} shows that
the zeros on the open upper unit semicircle are
$e^{2\mathrm i\varphi_k}$ for $S_n(x)$ and
$e^{2\mathrm i\theta_k}$ for $T_n(x)$.

By Lemma~\ref{angle-lemma}, we have
$\theta_k<\varphi_k$
for every $k$ for which $\varphi_k$ is defined.
Moreover, whenever $\theta_{k+1}$ exists,
\[
\varphi_k<
\frac{(k+\frac12)\pi}{n}
<\frac{(k+1)\pi}{n}
<\theta_{k+1}.
\]
Thus, as $\theta$ increases from $0$ to $\pi/2$,
the zeros on the open upper unit semicircle occur
in the following order. If $n=2m$, the order is
\[
e^{2\mathrm i\theta_1}\ (T_n),\
e^{2\mathrm i\varphi_1}\ (S_n),\ldots,
e^{2\mathrm i\theta_{m-1}}\ (T_n),\
e^{2\mathrm i\varphi_{m-1}}\ (S_n).
\]
If $n=2m+1$, the order is
\[
e^{2\mathrm i\theta_1}\ (T_n),\
e^{2\mathrm i\varphi_1}\ (S_n),\ldots,
e^{2\mathrm i\varphi_{m-1}}\ (S_n),\
e^{2\mathrm i\theta_m}\ (T_n).
\]
The zeros are simple by Lemma~\ref{angle-lemma},
since
\[
\frac{d}{d\theta}(-\sec^2\theta)
=-2\sec^2\theta\tan\theta\ne0
\qquad(0<\theta<\pi/2).
\]
The factors in the definitions of $S_n(x)$ and $T_n(x)$
are nonzero on the open upper unit semicircle.
Finally, $S_n(x)$ and $T_n(x)$ have real coefficients.
Their zeros on the open lower unit semicircle are
therefore the complex conjugates of those on the
open upper unit semicircle, as desired.
\end{proof}

\begin{corollary}\label{MN-interlacing}
Let $\lambda=0$, $-\frac12<r\le\frac12$ and $n\ge3$.
The zeros of $M_n(x)$ and $N_n(x)$ are real, negative,
and simple. Read from right to left, they strictly
alternate, starting with the zero of $M_n(x)$ in
$(-1,0)$. All the remaining zeros lie in $(-\infty,-1)$.
\end{corollary}
\begin{proof}
This follows from Lemma~\ref{angle-lemma}. Indeed,
$\theta_k<\varphi_k$
for every $k$ for which $\varphi_k$ is defined.
Moreover, whenever $\theta_{k+1}$ exists, we have
$\varphi_k<\theta_{k+1}$.
Since $-\sec^2\theta$ is strictly decreasing on
$(0,\pi/2)$, the zeros below $-1$ alternate.
The remaining zero of $M_n(x)$ lies in $(-1,0)$,
so it is the rightmost zero. This proves the corollary.
\end{proof}

\begin{remark}
The alternating $\gamma$-positivity established in
Theorem~\ref{thm:three} holds for the full parameter
range $r>-\frac12$ and $\lambda>-2$, whereas the
unit-circle interlacing theorem is proved for
$\lambda=0$ and $-\frac12<r\le\frac12$.
It is natural to ask whether the zero-interlacing
result extends to a larger region of the parameter
plane.
\end{remark}

\end{document}